\documentclass[11pt,a4paper]{article}

\usepackage[english]{babel}
\usepackage[utf8]{inputenc}
\usepackage[margin=2.6cm]{geometry}
\usepackage{amsmath,amsthm,amssymb}
\usepackage{graphicx}
\usepackage{microtype}
\usepackage{authblk}
\usepackage{xcolor}
\usepackage[colorlinks=true,linkcolor=blue!60!black,citecolor=green!40!black,urlcolor=blue!60!black]{hyperref}

\theoremstyle{plain}
\newtheorem{theorem}{Theorem}[section]
\newtheorem{proposition}[theorem]{Proposition}
\newtheorem{lemma}[theorem]{Lemma}
\newtheorem{corollary}[theorem]{Corollary}
\theoremstyle{definition}

\theoremstyle{remark}
\newtheorem{remark}[theorem]{Remark}

\numberwithin{equation}{section}

\newcommand{\Gcl}{G_0^{\mathrm{cl}}}
\newcommand{\Scl}{\Sigma^{\mathrm{cl}}}
\newcommand{\Wcl}{W^{\mathrm{cl}}}
\newcommand{\kcl}{\kappa^{\mathrm{cl}}}
\newcommand{\kr}{\kappa^{(r)}}
\newcommand{\Mr}{M^{(r)}_n}

\title{Maximal cliques in random graphs and hypergraphs:\\
asymptotic enumeration, oscillations,\\
localisation, and concentration}

\author[1]{Olivier Bodini}

\affil[1]{LAGA, Universit\'e Sorbonne Paris Nord, CNRS, UMR 7539, 99 av.\ J.-B.\ Cl\'ement, 93430 Villetaneuse, France\protect\\ \texttt{olivier.bodini@univ-paris13.fr}}

\date{}

\begin{document}

\maketitle

\begin{abstract}
We study the number $\Mr$ of maximal cliques of the random $r$-uniform hypergraph
$G^{(r)}(n,p)$, where $r\ge2$ and $p\in\,]0,1[$ are fixed; $r=2$ is the Erd\H{o}s--R\'enyi random
graph $G(n,p)$. For graphs, Olej\'ar and Toman showed that, with probability tending to one,
almost all maximal cliques have one of two consecutive sizes, approximately
$\log n-\log\log\log n$ with $\log=\log_{1/p}$, and that $M_n=n^{\frac12\log n-\log\log n+O(1)}$.
We refine the first-moment analysis: we determine $\mathbb E(M_n)$ up to a factor $1+o(1)$ as an
explicit finite lattice sum, show that $\ln\mathbb E(M_n)$ oscillates at the scale $\ln\ln n$, and
locate the two contributing sizes around an explicit real number
$k^\sharp_n=\log n-\log\log\log n+o(1)$. We also prove that $M_n/\mathbb E(M_n)\to1$ in $L^1$.
For hypergraphs with $r\ge3$, the picture is different. Let $K_n$ be the real solution
of $\ln(1/p)\binom{K_n}{r-1}=\ln n$. We show that only the two sizes $\lfloor K_n\rfloor$ and
$\lfloor K_n\rfloor+1$ contribute, we determine $\mathbb E(\Mr)$ up to a factor $1+o(1)$ as a sum
of two explicit terms, and we show that $\ln\mathbb E(\Mr)$ oscillates at the much larger scale
$(\ln n)^{(r-2)/(r-1)}$, with a profile $\frac12\theta(1-\theta)$ in the fractional part
$\theta$ of $K_n$. The leading term is
$\frac{r-1}{r}\big(\frac{(r-1)!}{\ln(1/p)}\big)^{1/(r-1)}(\ln n)^{r/(r-1)}$, which disproves a
conjecture of Sakurai and Tokushige for every $r\ge3$. Finally, $\Mr/\mathbb E(\Mr)\to1$ in
$L^1$ for every $r\ge2$.
\end{abstract}



\section{Introduction}\label{sec:intro}

Let $r\ge2$ and $p\in\,]0,1[$ be fixed. The random $r$-uniform hypergraph $G^{(r)}(n,p)$ has
vertex set $\{1,\dots,n\}$, and each of the $\binom nr$ possible hyperedges is present
independently with probability $p$; for $r=2$ this is the Erd\H{o}s--R\'enyi random graph
$G(n,p)$. A \emph{clique} is a set of vertices all of whose $r$-subsets are hyperedges, and a
\emph{maximal clique} is a clique that is maximal by inclusion. We denote by $\Mr$ the number of
maximal cliques of $G^{(r)}(n,p)$, and simply $M_n=M^{(2)}_n$ for graphs.

Maximal cliques of graphs are the symmetric closed patterns of the reflexive adjacency matrix,
that is, the symmetric counterpart of formal concepts (maximal bicliques) of a random binary
matrix, studied in the companion paper~\cite{BBDconcepts}.

For graphs, both the number and the order distribution of maximal cliques were studied by
Olej\'ar and Toman~\cite{OlejarToman97}. In their terminology, a property holds ``almost surely''
if its probability tends to one; we shall say \emph{with high probability} (w.h.p.). By a
second-moment argument, their Theorem~3.1 shows that, w.h.p., the number of maximal cliques of each
order $k$ in a range containing all relevant orders is asymptotic to its expectation. Their
Theorem~3.2 shows that, w.h.p., almost all maximal cliques have one of the two consecutive orders
$\lfloor r_3\rfloor$, $\lceil r_3\rceil$, where $r_3=\log n-\log\log\log n+O(1)$ is explicit, and
that $M_n=n^{\frac12\log n-\log\log n+O(1)}$; their proof shows moreover that, w.h.p., $M_n$ lies
within a factor at most $2+o(1)$ of the largest of the two expected counts of maximal cliques of
orders $\lfloor r_3\rfloor$ and $\lceil r_3\rceil$. Later, Sakurai and
Tokushige~\cite{SakuraiT22} determined $\mathbb E(M_n)$ up to a factor $n^{O(1)}$, and stated a
conjecture for $\mathbb E(\Mr)$ when $r\ge3$. Bl\"asius, Katzmann and
Stegehuis~\cite{BlasiusKS23} give bounds on the number of maximal cliques of $G(n,p)$ in other
ranges of $p$, and in inhomogeneous and geometric random graph models.

\paragraph{Our contributions for graphs ($r=2$).}
Building on the results of Olej\'ar and Toman, we give a finer asymptotic analysis of the first
moment. We give a closed-form expansion of $\ln\mathbb E(M_n)$ up to an additive $O(\ln\ln n)$,
whereas the closed-form estimates recalled above hold up to an additive $O(\ln n)$
(Theorem~\ref{thm:clsecond}), then
$\mathbb E(M_n)$ up to a factor $1+o(1)$ as an explicit sum over a bounded number of sizes
(Theorem~\ref{thm:clprecise}). The remainder of the second-order expansion oscillates at the scale
$\ln\ln n$: it has no expansion of the form $c\ln\ln n+o(\ln\ln n)$, and we determine its set of
limit points (Corollary~\ref{cor:closc}). We locate the two contributing sizes around the maximizer
$k^\sharp$ of an explicit concave profile, which yields
$\mathbb E(M_n)\sim\kcl_{\lfloor k^\sharp\rfloor}+\kcl_{\lfloor k^\sharp\rfloor+1}$, and we check
that this localisation is consistent with that of Olej\'ar and Toman
(Corollary~\ref{cor:cltwopoint} and Remark~\ref{rem:OT}). Finally, by a variance estimate for the
contribution of the typical sizes, we show that $M_n/\mathbb E(M_n)\to1$ in $L^1$
(Theorem~\ref{thm:clconc}); convergence in probability can also be derived from the size-by-size
second-moment bounds of~\cite{OlejarToman97}.

\paragraph{Our contributions for hypergraphs ($r\ge3$).}
Let $K_n$ be the real solution of $\ln(1/p)\binom{K_n}{r-1}=\ln n$, and $\theta_n$ its fractional
part. We prove that only the two sizes $\lfloor K_n\rfloor$ and $\lfloor K_n\rfloor+1$ contribute,
and we determine $\mathbb E(\Mr)$ up to a factor $1+o(1)$ as the sum of two explicit terms
(Theorem~\ref{thm:hyptwo}). We deduce an expansion of $\ln\mathbb E(\Mr)$ in which the rounding of
$K_n$ contributes $\frac{D_n}2\theta_n(1-\theta_n)$, with $D_n\asymp(\ln n)^{(r-2)/(r-1)}$, so
that $\ln\mathbb E(\Mr)$ oscillates at this scale (Theorem~\ref{thm:hypexp} and
Corollary~\ref{cor:hyposc}). We identify which of the two sizes dominates
(Proposition~\ref{prop:hyptrans}), prove concentration (Theorem~\ref{thm:hypconc}), and show that
the leading term of $\ln\mathbb E(\Mr)$ is
$\frac{r-1}{r}\big(\frac{(r-1)!}{L}\big)^{1/(r-1)}(\ln n)^{r/(r-1)}$, with $L=\ln(1/p)$; this
contradicts Conjecture~1 of~\cite{SakuraiT22} for every $r\ge3$ (Corollary~\ref{cor:conj}).

The difference between $r=2$ and $r\ge3$ has a simple origin. The quantity
$\ln\big(n\,p^{\binom k{r-1}}\big)$, which governs the probability that a clique of size $k$ is
maximal, decreases by $L\binom k{r-2}$ when $k$ increases by one. For $r=2$, this step is the
constant $L$, the maximality factor varies smoothly over a window of $O(1)$ sizes, and the
integrality of $k$ produces oscillations of order $\ln\ln n$. For $r\ge3$, the step tends to
infinity, the maximality factor acts as a sharp threshold at $k=K_n$, and the cost of rounding is
governed by the curvature of the main term, of order $(\ln n)^{(r-2)/(r-1)}$
(Remark~\ref{rem:compare}).

\paragraph{Organisation.}
Section~\ref{sec:model} fixes notation and gives the exact formula for $\mathbb E(\Mr)$.
Sections~\ref{sec:order} to~\ref{sec:conc} deal with graphs: second-order expansion and
localisation, asymptotics up to a factor $1+o(1)$ and oscillations, refined localisation of the
typical sizes, and concentration. Section~\ref{sec:hyp} deals with hypergraphs, and
Section~\ref{sec:conclusion} discusses open questions.

\section{Model, notation and exact formula}\label{sec:model}

Throughout, $r\ge2$ and $p\in\,]0,1[$ are fixed, $\ln$ is the natural logarithm,
$\log=\log_{1/p}$ is the logarithm in base $1/p$, and
\[
L=\ln(1/p),\qquad N=\ln n,\qquad h(t)=t\ln t-t .
\]
For real $x$ and an integer $j\ge0$, we write
$\binom xj=x(x-1)\cdots(x-j+1)/j!$, a polynomial in $x$; in particular $\binom kj=0$ for integers
$0\le k<j$. Constants depend only on $r$ and $p$, and inequalities are claimed for $n$ large
enough.

\begin{lemma}\label{lem:exact}
For $n\ge r$,
\[
\mathbb E(\Mr)=\sum_{k=1}^n\kr_k,\qquad
\kr_k=\binom nk\,p^{\binom kr}\Big(1-p^{\binom k{r-1}}\Big)^{n-k}.
\]
\end{lemma}

\begin{proof}
A set $K$ of $k\ge1$ vertices is a clique if and only if its $\binom kr$ $r$-subsets are
hyperedges. A clique $K$ is maximal if and only if, for every vertex $w\notin K$, the set
$K\cup\{w\}$ is not a clique, that is, at least one of the $\binom k{r-1}$ sets $\{w\}\cup S$,
with $S\subseteq K$ and $|S|=r-1$, is not a hyperedge (the other $r$-subsets of $K\cup\{w\}$
lie in $K$). These events depend on pairwise disjoint families of $r$-sets: the $r$-subsets of
$K$, and, for each $w\notin K$, the $r$-sets with exactly one vertex $w$ outside $K$. They are
therefore independent, with probabilities $p^{\binom kr}$ and $1-p^{\binom k{r-1}}$. The empty
set is not a maximal clique, since $\{w\}$ is a clique for every vertex $w$. We conclude by
linearity of expectation. Note that $\kr_k=0$ for $1\le k\le r-2$: such a set is extended by any
vertex.
\end{proof}

For $r=2$, we write $\kcl_k=\kappa^{(2)}_k=\binom nk p^{\binom k2}(1-p^k)^{n-k}$.

\begin{remark}\label{rem:diag}
For $r=2$ and $1\le k\le n$, $\kcl_k=p^{-k/2}\,\kappa(n,n,k,k,p)^{1/2}$, where
$\kappa(n,n,k,k,p)=\binom nk^2p^{k^2}(1-p^k)^{2(n-k)}$ is the expected number of closed patterns of
size $(k,k)$ of a random $n\times n$ binary matrix~\cite{BBDconcepts}. Thus, up to the factor
$p^{-k/2}$, the expected number of maximal cliques of size $k$ is the square root of the
corresponding diagonal term of the bipartite problem. This explains why the constants of
Sections~\ref{sec:order}--\ref{sec:precise} are those of the square bipartite case divided by two
(Remark~\ref{rem:clcompare}); it does not reduce one problem to the other, since the bipartite
expectation also involves non-diagonal sizes.
\end{remark}

We shall use the following elementary facts. For integers $1\le k\le r'$,
\begin{equation}\label{eq:F1}
k\ln r'-k\ln k\le\ln\binom{r'}k\le k\ln r'-h(k).
\end{equation}
Moreover, $1-t\le e^{-t}$ for $t\in[0,1]$, and $1-t\ge e^{-2t}$ for $t\in[0,1/2]$. Stirling's
bounds~\cite[(5.6.1)]{OlverLBC10} read, for $t>0$,
\begin{equation}\label{eq:Stirling}
h(t)+\tfrac12\ln(2\pi t)\le\ln\Gamma(t+1)\le h(t)+\tfrac12\ln(2\pi t)+\tfrac1{12t}.
\end{equation}
Finally, we shall use twice the following lemma on fractional parts.

\begin{lemma}\label{lem:frac}
Let $(x_n)$ be a real sequence with $x_n\to+\infty$ and $x_{n+1}-x_n\to0$. Then every
$\theta\in[0,1]$ is a limit point of the fractional parts $\{x_n\}$. Consequently, if $\phi$ is
continuous and $1$-periodic on $\mathbb R$, the set of limit points of $\phi(x_n)$ is
$\phi([0,1])$.
\end{lemma}

\begin{proof}
Let $\theta\in[0,1)$ and $\varepsilon>0$, and let $n_0$ be such that $|x_{n+1}-x_n|<\varepsilon$
for $n\ge n_0$. For every integer $j$ with $j+\theta>x_{n_0}$, let $n_j$ be the smallest $n>n_0$
with $x_n\ge j+\theta$. Then $x_{n_j-1}<j+\theta$, hence
$0\le x_{n_j}-(j+\theta)<\varepsilon$, and $n_j\to\infty$ as $j\to\infty$. Hence $\theta$ is
a limit point of $\{x_n\}$, approached from the right; the case $\theta=1$ is the case $\theta=0$
approached from the left, and it is equivalent for a $1$-periodic $\phi$. The second claim follows:
the limit points of $\phi(x_n)$ lie in the compact set $\phi([0,1])$, and $\phi(\theta)$ is the
limit of $\phi(x_{n_j})$ along the above subsequences, by continuity and periodicity.
\end{proof}

\section{Graphs: order of magnitude and localisation}\label{sec:order}

In Sections~\ref{sec:order}--\ref{sec:conc}, $r=2$. We set
\[
k_0=\frac NL=\log n,\qquad\ell=\ln k_0,\qquad\beta=\frac\ell L=\log\log n,
\]
and, for a size $k$, $u=N-kL$, so that $np^k=e^u$. We also set
\[
\Gcl=\frac{N^2}{2L}+\frac N2-h(k_0),\qquad\Scl=\beta\ln\beta-\beta,\qquad
\Psi(u)=\beta u-e^u-\frac{u^2}{2L}-\frac u2,
\]
and, with $\tau'=2+14L$,
\[
\Wcl=\bigl\{k\in\{1,\dots,n\} : |u-\ln\beta|\le\tau'\bigr\},
\]
which has at most $2\tau'/L+1=O(1)$ elements. Let $\Delta(s)=e^s-1-s\ge0$. By convexity of
$t\mapsto t\ln t$, $h(k_0)-h(k)\le(k_0-k)\ell=\beta u$ for $0<k\le k_0$, and
$h(k)-h(k_0)\ge(k-k_0)\ell\ge0$ for $k\ge k_0$. Substituting $k=(N-u)/L$ gives the identity
\begin{equation}\label{eq:F4cl}
kN-L\binom k2=\frac{N^2-u^2}{2L}+\frac{N-u}{2}.
\end{equation}

\begin{theorem}\label{thm:clsecond}
With $p\in\,]0,1[$ fixed,
\[
\ln\mathbb E(M_n)=\Gcl+\Scl+O(\ln\ln n),
\]
that is,
\[
\ln\mathbb E(M_n)=\frac{1}{2L}\left(\ln^2n-2\ln n\,\ln\frac{\ln n}{L}+(L+2)\ln n\right)
+\log\log n\,\bigl(\ln\log\log n-1\bigr)+O(\ln\ln n).
\]
In particular,
\[
\ln\mathbb E(M_n)=\frac{1}{2L}\bigl(\ln^2n-2\ln n\,\ln\ln n\bigr)+O(\ln n),\qquad\text{i.e.}\qquad
\mathbb E(M_n)=n^{\frac12\log n}(\ln n)^{-\log n}\,n^{O(1)}.
\]
\end{theorem}

The last estimate is the theorem of Sakurai and Tokushige~\cite{SakuraiT22}; the same
quasi-polynomial order had been obtained earlier, with high probability for $M_n$ itself, by
Olej\'ar and Toman~\cite[Theorem~3.2]{OlejarToman97}.

\begin{proof}
\emph{Lower bound.} Let $\tilde k=\lceil k_0-\ln\beta/L\rceil$, so that
$\tilde u=N-\tilde kL\in\,]\ln\beta-L,\ln\beta]$; in particular $0<\tilde u=O(\ln\ell)$ and
$k_0/e\le\tilde k\le k_0$ for $n$ large. Since $(n)_k\ge n^k(1-k/n)^k\ge n^ke^{-2k^2/n}$ for
$k\le n/2$, \eqref{eq:Stirling} gives
$\ln\binom n{\tilde k}\ge\tilde kN-h(\tilde k)-\frac12\ln(2\pi\tilde k)-1$. As $\ln t\ge\ell-1$ on
$[\tilde k,k_0]$, $h(k_0)-h(\tilde k)\ge(k_0-\tilde k)(\ell-1)=\beta\tilde u-\tilde u/L$. Since
$p^{\tilde k}=e^{\tilde u}/n\le1/2$ and $\ln(1-t)\ge-t-t^2$ on $[0,1/2]$,
$(n-\tilde k)\ln(1-p^{\tilde k})\ge-e^{\tilde u}-e^{2\tilde u}/n\ge-e^{\tilde u}-1$.
With~\eqref{eq:F4cl},
\[
\ln\kcl_{\tilde k}\ge\Gcl+\bigl(\beta\tilde u-e^{\tilde u}\bigr)-\frac{\tilde u^2}{2L}-\frac{\tilde u}{2}
-\frac{\tilde u}{L}-\frac12\ln(2\pi\tilde k)-2.
\]
Writing $\tilde u=\ln\beta-s$ with $s\in[0,L[$, we have
$\beta\tilde u-e^{\tilde u}=\Scl-\beta(e^{-s}-1+s)\ge\Scl-\beta L=\Scl-\ell$. The terms in $\tilde u$
are $O((\ln\ell)^2)$ and $\frac12\ln(2\pi\tilde k)\le\frac12\ell+1$. Hence
$\ln\mathbb E(M_n)\ge\ln\kcl_{\tilde k}\ge\Gcl+\Scl-2\ell$ for $n$ large.

\emph{Upper bound.} By~\eqref{eq:F1} and~\eqref{eq:F4cl}, for every $1\le k\le n$,
\begin{equation}\label{eq:clup}
\ln\kcl_k\le\Gcl-\frac{u^2}{2L}-\frac u2-\bigl(h(k)-h(k_0)\bigr)+(n-k)\ln(1-p^k).
\end{equation}
\emph{Case $k\ge k_0$ (i.e.\ $u\le0$).} The last term is nonpositive,
$-\frac{u^2}{2L}-\frac u2\le\frac L8$, and $h(k)-h(k_0)\ge(k-k_0)\ell$. Hence
$\ln\kcl_k\le\Gcl+L/8-(k-k_0)\ell$, and
$\sum_{k\ge k_0}\kcl_k\le e^{\Gcl+L/8}/(1-e^{-\ell})\le2e^{\Gcl+L/8}$.

\emph{Case $k<k_0$ (i.e.\ $u>0$).} Then $-\frac{u^2}{2L}-\frac u2<0$, $h(k_0)-h(k)\le\beta u$, and,
with $\eta=k_0/n$, $(n-k)\ln(1-p^k)\le-(n-k)p^k\le-(1-\eta)e^u$. Writing
$u=\ln\frac{\beta}{1-\eta}+s$,
\begin{equation}\label{eq:clcase2}
\ln\kcl_k\le\Gcl+\beta u-(1-\eta)e^u=\Gcl+\Scl+\beta\ln\frac1{1-\eta}-\beta\Delta(s)
\le\Gcl+\Scl+1-\beta\Delta(s).
\end{equation}
There are fewer than $k_0=e^\ell$ such values of $k$. Altogether,
$\mathbb E(M_n)\le2e^{\Gcl+L/8}+e^{\Gcl+\Scl+1+\ell}$, hence
$\ln\mathbb E(M_n)\le\Gcl+\Scl+\ell+2$ for $n$ large.

Finally, $h(k_0)=\frac NL\ln\frac NL-\frac NL$ gives the explicit form of $\Gcl$,
$\ell=O(\ln\ln n)$, and $\Scl=O(\ln\ln n\,\ln\ln\ln n)$.
\end{proof}

\begin{corollary}\label{cor:clloc}
We have $\sum_{k\in\Wcl}\kcl_k=(1-o(1))\,\mathbb E(M_n)$: on average, almost all maximal cliques of
$G(n,p)$ have $\log n-\log\log\log n+O(1)$ vertices. Moreover, for $n$ large, every integer
maximizer $k^\natural$ of $\kcl_k$ over $1\le k\le n$ lies in $\Wcl$.
\end{corollary}

\begin{proof}
By the proof of Theorem~\ref{thm:clsecond}, $\mathbb E(M_n)\ge\kcl_{\tilde k}\ge e^{\Gcl+\Scl-2\ell}$.
The terms with $k\ge k_0$ sum to at most $2e^{\Gcl+L/8}=o(e^{\Gcl+\Scl-2\ell})$, since
$\Scl/\ell=(\ln\beta-1)/L\to\infty$. If $k<k_0$ and $k\notin\Wcl$, then $|u-\ln\beta|>\tau'$, so the
parameter $s$ of~\eqref{eq:clcase2} satisfies $|s|\ge\tau'-\ln\frac1{1-\eta}\ge\tau'-1$; since
$\Delta(s)\ge|s|-1$, we get $\Delta(s)\ge\tau'-2=14L$ and $\ln\kcl_k\le\Gcl+\Scl+1-14\ell$. There
are fewer than $e^\ell$ such terms, so they sum to at most $e^{\Gcl+\Scl+1-13\ell}=o(e^{\Gcl+\Scl-2\ell})$.
This proves the first claim, since $k=k_0-u/L=\log n-\log\log\log n+O(1)$ on $\Wcl$. The bounds above
also show that every individual term outside $\Wcl$ is smaller than $e^{\Gcl+\Scl-2\ell}\le\kcl_{\tilde k}$ for
$n$ large, which gives the last claim.
\end{proof}

\section{Graphs: asymptotics up to a factor \texorpdfstring{$1+o(1)$}{1+o(1)} and oscillations}\label{sec:precise}

\begin{theorem}\label{thm:clprecise}
With $p\in\,]0,1[$ fixed,
\[
\mathbb E(M_n)=\bigl(1+o(1)\bigr)\,\frac{e^{\Gcl}}{\sqrt{2\pi k_0}}\sum_{k\in\Wcl}e^{\Psi(N-kL)}.
\]
Consequently, $\ln\mathbb E(M_n)=\Gcl-\frac12\ln k_0+\max_{k\in\Wcl}\Psi(N-kL)+O(1)$.
\end{theorem}

\begin{proof}
By Corollary~\ref{cor:clloc}, it suffices to show that, uniformly for $k\in\Wcl$,
\begin{equation}\label{eq:unifcl}
\ln\kcl_k=\Gcl-\tfrac12\ln(2\pi k_0)+\Psi(u)+O\Big(\frac{(\ln\ell)^2}{\ln n}\Big).
\end{equation}
On $\Wcl$, $|u|=O(\ln\ell)$ and $k=k_0-u/L$ is of order $\ln n$. We have
$\ln\binom nk=kN-h(k)-\frac12\ln(2\pi k)+O(1/k+k^2/n)$ by~\eqref{eq:Stirling} and
$0\ge\ln((n)_k/n^k)\ge-k^2/n$; $h(k)=h(k_0)-\beta u+O(u^2/(L^2k_0))$, since
$h(k)-h(k_0)-(k-k_0)\ln k_0=\int_{k_0}^k(\ln t-\ln k_0)\,dt$;
$\frac12\ln(2\pi k)=\frac12\ln(2\pi k_0)+O(|u|/(Lk_0))$; and
$(n-k)\ln(1-p^k)=-e^u+O((ke^u+e^{2u})/n)$. Combining with~\eqref{eq:F4cl},
\[
\ln\kcl_k=\frac{N^2-u^2}{2L}+\frac{N-u}{2}-h(k_0)+\beta u-\tfrac12\ln(2\pi k_0)-e^u
+O\Big(\frac{(\ln\ell)^2}{\ln n}\Big),
\]
which is~\eqref{eq:unifcl}. Since $\Wcl$ has $O(1)$ elements, the logarithm of the sum is
$\max_{\Wcl}\Psi+O(1)$.
\end{proof}

For $\xi\in\mathbb R$, let
\[
\delta_L(\xi)=\min_{j\in\mathbb Z}\Delta\bigl(L(\xi-j)\bigr).
\]
The function $\delta_L$ is continuous, $1$-periodic, vanishes at the integers, and its maximum is
$c_L=\lambda_L-1-\ln\lambda_L>0$, with $\lambda_L=L/(e^L-1)$, attained when the two lattice points
around the minimum of $\Delta$ give the same value. Let
\[
\xi_n=\log n-\log\log\log n=k_0-\frac{\ln\beta}{L}.
\]

\begin{corollary}\label{cor:closc}
With $p\in\,]0,1[$ fixed,
\[
\ln\mathbb E(M_n)=\Gcl+\Scl-\tfrac12\ln k_0-\frac{(\ln\beta)^2}{2L}-\beta\,\delta_L(\xi_n)
+O(\ln\ln\ln n).
\]
Consequently, the remainder $r^{\mathrm{cl}}(n)=\ln\mathbb E(M_n)-\Gcl-\Scl$ satisfies
\[
\frac{r^{\mathrm{cl}}(n)}{\ln\ln n}=-\frac12-\frac1L\,\delta_L(\xi_n)+o(1),
\]
the set of limit points of $r^{\mathrm{cl}}(n)/\ln\ln n$ is the interval
$\big[-\frac12-\frac{c_L}{L},-\frac12\big]$, and there is no constant $c$ such that
$r^{\mathrm{cl}}(n)=c\ln\ln n+o(\ln\ln n)$.
\end{corollary}

\begin{proof}
For $k\in\Wcl$, write $u=\ln\beta+s$ with $|s|\le\tau'$. Since $\beta u-e^u=\Scl-\beta\Delta(s)$,
\[
\Psi(u)=\Scl-\frac{(\ln\beta)^2}{2L}-\beta\Delta(s)+O(\ln\beta).
\]
Moreover, $s=N-kL-\ln\beta=L(\xi_n-k)$, so $s$ ranges over
$L(\xi_n-\mathbb Z)\cap[-\tau',\tau']$ when $k$ ranges over $\Wcl$. Since $\Delta$ is convex with
minimum at $0$, its minimum over the lattice $L(\xi_n-\mathbb Z)$ is attained at one of the two
lattice points adjacent to $0$, which lie in $[-L,L]\subseteq[-\tau',\tau']$; this minimum is
$\delta_L(\xi_n)$. Hence
$\max_{\Wcl}\Psi=\Scl-(\ln\beta)^2/(2L)-\beta\delta_L(\xi_n)+O(\ln\beta)$, and
Theorem~\ref{thm:clprecise} gives the expansion, since $\ln\beta=O(\ln\ln\ln n)$.

Next, $\frac12\ln k_0=\frac12\ln\ln n+O(1)$, $\beta=(\ln\ln n-\ln L)/L$ and
$(\ln\beta)^2=o(\ln\ln n)$, which gives the expression of $r^{\mathrm{cl}}(n)/\ln\ln n$.
Finally, $\xi_n\to\infty$ and, by the mean value theorem applied to
$t\mapsto\frac tL-\frac1L\ln\big(\frac1L\ln\frac tL\big)$ between $\ln n$ and $\ln(n+1)$,
$\xi_{n+1}-\xi_n=O(1/n)\to0$. Lemma~\ref{lem:frac}, applied to $\delta_L$, shows that the limit
points of $\delta_L(\xi_n)$ form the interval $[0,c_L]$.
\end{proof}

\begin{remark}\label{rem:clcompare}
In the companion paper~\cite{BBDconcepts}, the expected number $C$ of closed patterns of a random
$n\times n$ binary matrix with Bernoulli($p$) entries satisfies
$\ln\mathbb E(C)=G_0+\Sigma-\ln k_0-(\ln\beta)^2/L-2\beta\delta_L(\xi_n)+O(\ln\ln\ln n)$, with
$G_0=N^2/L-2h(k_0)=2\Gcl-\ln n$ and $\Sigma=2\Scl$. Comparing with Corollary~\ref{cor:closc},
\[
\mathbb E(C)=n^{-1}\,\mathbb E(M_n)^2\,e^{O(\ln\ln\ln n)}.
\]
In particular, the oscillating terms are exactly proportional, and the amplitude of the oscillation
of the remainder, measured in units of $\ln\ln n$, is halved. The oscillation is therefore not a
bipartite phenomenon: a single integrality constraint suffices.
\end{remark}

\begin{remark}
Numerically, for $p=1/2$ and $n=10^k$ with $k\in\{6,12,24,48,96\}$, the remainder
$r^{\mathrm{cl}}(n)$ equals $-3.44$, $-4.40$, $-5.32$, $-6.19$ and $-7.05$, and the logarithm of the
right-hand side of Theorem~\ref{thm:clprecise} differs from $\ln\mathbb E(M_n)$ by less than $0.03$;
for $p=0.1$ the difference is less than $0.06$, and for $p=0.9$ it decreases from $2.9$ to $0.28$.
\end{remark}

\section{Graphs: refined localisation of typical maximal-clique sizes}\label{sec:typical}

Since $\Psi''(u)=-e^u-1/L<0$ and $\Psi'(u)=\beta-e^u-u/L-\frac12$ decreases from $+\infty$ to
$-\infty$, the function $\Psi$ is strictly concave on $\mathbb R$ and has a unique critical point
$u^\sharp$. Let
\[
k^\sharp=\frac{N-u^\sharp}{L}=\log n-\frac{u^\sharp}{L}.
\]

\begin{corollary}\label{cor:cltwopoint}
With $p\in\,]0,1[$ fixed:
\begin{itemize}
\item[(i)] $k^\sharp=\xi_n+\dfrac{1}{L\beta}\Big(\dfrac{\ln\beta}{L}+\dfrac12\Big)\bigl(1+o(1)\bigr)$;
in particular $k^\sharp>\xi_n$ for $n$ large, and $k^\sharp-\xi_n\to0$;
\item[(ii)] for $n$ large, every integer maximizer $k^\natural$ of $\kcl_k$ belongs to
$\{\lfloor k^\sharp\rfloor,\lfloor k^\sharp\rfloor+1\}$;
\item[(iii)] the expected number of maximal cliques whose size is not in
$\{\lfloor k^\sharp\rfloor,\lfloor k^\sharp\rfloor+1\}$ is $o(\mathbb E(M_n))$; in particular,
$\mathbb E(M_n)=(1+o(1))\big(\kcl_{\lfloor k^\sharp\rfloor}+\kcl_{\lfloor k^\sharp\rfloor+1}\big)$.
\end{itemize}
\end{corollary}

A two-size localisation, with high probability, was established earlier by Olej\'ar and
Toman~\cite[Theorem~3.2]{OlejarToman97}; Remark~\ref{rem:OT} compares the two descriptions.

\begin{proof}
(i) We have $\Psi'(\ln\beta)=-\ln\beta/L-\frac12<0$ and
$\Psi'(\ln(\beta/2))=\beta/2-\ln(\beta/2)/L-\frac12>0$ for $n$ large, so
$\ln(\beta/2)<u^\sharp<\ln\beta$. The equation $\Psi'(u^\sharp)=0$ reads
$e^{u^\sharp}=\beta(1-w)$ with $w=(u^\sharp/L+\frac12)/\beta\in\,]0,\frac12[$, and
$w=\frac1\beta(\frac{\ln\beta}L+\frac12)(1+o(1))$ since $u^\sharp=\ln\beta+O(1)$. Hence
$u^\sharp=\ln\beta+\ln(1-w)=\ln\beta-w(1+O(w))$, and
$k^\sharp-\xi_n=(\ln\beta-u^\sharp)/L=w(1+O(w))/L$.

(ii) and (iii). For every real $t$, since $\Psi'(u^\sharp+t')=e^{u^\sharp}(1-e^{t'})-t'/L$,
\[
\Psi(u^\sharp+t)-\Psi(u^\sharp)=-e^{u^\sharp}\Delta(t)-\frac{t^2}{2L}.
\]
Let $k_1=\lfloor k^\sharp\rfloor$ and $k_2=k_1+1$, so that
$u_{k_1}=N-k_1L\in[u^\sharp,u^\sharp+L[$ and $u_{k_2}\in[u^\sharp-L,u^\sharp[$. Since
$\ln(\beta/2)<u^\sharp<\ln\beta$, we have
$|u_{k_i}-\ln\beta|\le L+\ln2\le\tau'$, i.e.\ $k_1,k_2\in\Wcl$. Let
$k\in\Wcl\setminus\{k_1,k_2\}$. If $k<k_1$, then $u_k\ge u_{k_1}+L$; since $\Psi$ is decreasing
on $[u^\sharp,+\infty[$ and, by concavity, its increments over intervals of length $L$ decrease
with the position of the interval,
\[
\Psi(u_k)\le\Psi(u_{k_1}+L)\le\Psi(u_{k_1})+\Psi(u^\sharp+L)-\Psi(u^\sharp)
\le\Psi(u_{k_1})-e^{u^\sharp}\Delta(L).
\]
Symmetrically, if $k>k_2$, then
$\Psi(u_k)\le\Psi(u_{k_2})-e^{u^\sharp}\Delta(-L)$. As
$e^{u^\sharp}\ge\beta/2$ and $\Delta(L)>\Delta(-L)>0$, every
$k\in\Wcl\setminus\{k_1,k_2\}$ satisfies
$\Psi(u_k)\le\max\bigl(\Psi(u_{k_1}),\Psi(u_{k_2})\bigr)-\beta\Delta(-L)/2$, hence, by~\eqref{eq:unifcl},
$\kcl_k\le e^{-\beta\Delta(-L)/2+o(1)}\max(\kcl_{k_1},\kcl_{k_2})$. Since
$k^\natural\in\Wcl$ by Corollary~\ref{cor:clloc}, this proves~(ii). Since $\Wcl$ has $O(1)$ elements
and $\beta\to\infty$, the terms of $\Wcl\setminus\{k_1,k_2\}$ contribute
$o(\mathbb E(M_n))$, and so do the terms outside $\Wcl$, by Corollary~\ref{cor:clloc}; this proves~(iii).
\end{proof}

\begin{remark}\label{rem:OT}
Olej\'ar and Toman~\cite[Theorem~3.2]{OlejarToman97} prove that, with high probability, almost all
maximal cliques have order $\lfloor r_3\rfloor$ or $\lceil r_3\rceil$, where, with $b=1/p$,
\[
r_3=\log_b n-\log_b\log_b\log_b n+\log_b\log_b e+\log_b(1-p)+1.
\]
Since $\log_b\log_b e=\log_b(1/L)$, this reads $r_3=\xi_n+\rho_p$, with
$\rho_p=1+\log_b\big((1-p)/L\big)$; and $\rho_p\in\,]0,1[$, because $1-p<L$ and $pL<1-p$ for
$p\in\,]0,1[$. The two descriptions are consistent. First, since $0<k^\sharp-\xi_n<\rho_p$ for $n$
large, $\lfloor k^\sharp\rfloor\le\lfloor r_3\rfloor\le\lfloor k^\sharp\rfloor+1$, so the order
$\lfloor r_3\rfloor$ always belongs to the pair of Corollary~\ref{cor:cltwopoint}, whereas
$\lceil r_3\rceil$ may lie outside it, in which case it carries $o(\mathbb E(M_n))$ maximal cliques
on average. Second, they agree on the dominant size. Let $f=\{k^\sharp\}$, $k_1=\lfloor k^\sharp\rfloor$
and $k_2=k_1+1$. Since $u_{k_1}-u^\sharp=Lf$ and $u_{k_2}-u^\sharp=L(f-1)$, the identity for
$\Psi(u^\sharp+t)-\Psi(u^\sharp)$ in the proof of Corollary~\ref{cor:cltwopoint}
and~\eqref{eq:unifcl} give
\[
\ln\frac{\kcl_{k_1}}{\kcl_{k_2}}=e^{u^\sharp}\bigl(\Delta(L(f-1))-\Delta(Lf)\bigr)+O(1)
=e^{u^\sharp}\bigl(L-(1-p)e^{Lf}\bigr)+O(1),
\]
with $e^{u^\sharp}\ge\beta/2\to\infty$. The bracket vanishes at $f=\log_b\big(L/(1-p)\big)=1-\rho_p$.
Hence, for every fixed $\varepsilon>0$, $\kcl_{k_2}=o(\kcl_{k_1})$ if $f\le1-\rho_p-\varepsilon$, and
$\kcl_{k_1}=o(\kcl_{k_2})$ if $f\ge1-\rho_p+\varepsilon$: away from the transitions, the dominant
size is $\lfloor k^\sharp+\rho_p\rfloor=\lfloor r_3+(k^\sharp-\xi_n)\rfloor$, which equals
$\lfloor r_3\rfloor$ unless the fractional part of $r_3$ lies within $k^\sharp-\xi_n=o(1)$ of $1$.
Corollary~\ref{cor:cltwopoint} adds to this picture the location $k^\sharp$ of the pair up to
$o(1)$, with the explicit correction~(i), and the first-moment asymptotics up to a factor $1+o(1)$.

Corollary~\ref{cor:cltwopoint} is also reminiscent of the two-point concentration of the clique
number of $G(n,p)$~\cite{BollobasE76}; here, the concentrated quantity is the size of a typical
maximal clique. The convergence in Corollary~\ref{cor:cltwopoint} is slow: the proof bounds the relative contribution
of the other sizes of $\Wcl$ by
$e^{-\beta\Delta(-L)/2+o(1)}=(\ln n)^{-\Delta(-L)/(2L)+o(1)}$. Numerically, for
$p\in\{0.1,0.5,0.9\}$ and $n=10^k$, $k\in\{6,12,24,48,96\}$, the integer maximizer always lies in
$\{\lfloor k^\sharp\rfloor,\lfloor k^\sharp\rfloor+1\}$, and these two sizes carry between
$85\%$ and $96\%$ of $\mathbb E(M_n)$ for $p=1/2$, and between $95\%$ and $99.9\%$ for $p=0.1$.
\end{remark}

\section{Graphs: concentration}\label{sec:conc}

Let $M_W$ be the number of maximal cliques whose size belongs to $\Wcl$.

\begin{theorem}\label{thm:clconc}
With $p\in\,]0,1[$ fixed, there is a constant $c_4$, depending only on $p$, such that
\[
\frac{\mathrm{Var}(M_W)}{\mathbb E(M_W)^2}=O\Big(\frac{(\ln n)^{c_4}}{n}\Big).
\]
Consequently, $M_n/\mathbb E(M_n)\to1$ in $L^1$ and in probability, $M_W/M_n\to1$ in probability,
$\ln M_n=\Gcl+\Scl+O(\ln\ln n)$ with probability $1-o(1)$, and, with probability $1-o(1)$, a
proportion $1-o(1)$ of the maximal cliques have size $\lfloor k^\sharp\rfloor$ or
$\lfloor k^\sharp\rfloor+1$.
\end{theorem}

\begin{proof}
A given set of $k$ vertices is a maximal clique with probability $p^{\binom k2}\mu_k$, where
$\mu_k=(1-p^k)^{n-k}$. For $n$ large, every $k\in\Wcl$ satisfies $k_0/2\le k<k_0$,
$e^u\le e^{\tau'}\beta$ and $p^k\le1/2$, so that
$\mu_k\ge\exp(-2e^u)\ge\exp(-2e^{\tau'}\beta)=k_0^{-2e^{\tau'}/L}$. Hence there is a constant $c_4$
with $1/\mu_k\le(\ln n)^{c_4/2}$ on $\Wcl$.

We have $\mathbb E(M_W^2)=\sum\mathbb P(K\text{ and }K'\text{ are maximal cliques})$, over ordered
pairs of vertex sets $K,K'$ with sizes $k,k'\in\Wcl$, including $K=K'$. Let $a=|K\cap K'|$.

\emph{Pairs with $a\ge1$.} Dropping the maximality conditions,
\[
\mathbb P(K,K'\text{ maximal})\le p^{\binom k2+\binom{k'}2-\binom a2}
=p^{\binom k2}\mu_k\,p^{\binom{k'}2}\mu_{k'}\,\frac{p^{-\binom a2}}{\mu_k\mu_{k'}}.
\]
For fixed $K$, the number of sets $K'$ of size $k'$ with $|K\cap K'|=a$ is $\binom n{k'}h_a$,
where $h_a$ is the probability that a uniform $k'$-subset meets $K$ in exactly $a$ vertices. By a
union bound over the $a$-subsets of $K$,
$h_a\le\binom ka\frac{(k')_a}{(n)_a}\le(k_0^2/n)^a$. Since $1\le a<k_0$, we have
$h_ap^{-\binom a2}\le e^{g(a)}$ with $g(a)=a(2\ell-N)+La(a-1)/2$. The function $g$ is convex, so its
maximum on $[1,k_0]$ is attained at an endpoint; $g(1)=2\ell-N$ and
$g(k_0)=2k_0\ell-\frac{Nk_0}2-\frac N2\le g(1)$ for $n$ large (recall $Lk_0=N$). Hence
$\sum_{a=1}^{k_0}h_ap^{-\binom a2}\le k_0e^{2\ell-N}=k_0^3/n$, and the contribution of these pairs to
$\mathbb E(M_W^2)$ is at most $(\ln n)^{c_4}k_0^3n^{-1}\,\mathbb E(M_W)^2$.

\emph{Pairs with $a=0$.} The events defining the maximality of $K$ and of $K'$ concern the following
sets of edges: the pairs inside $K$ and inside $K'$; for $w\notin K\cup K'$, the pairs between $w$
and $K$, and between $w$ and $K'$; and the $kk'$ crossed pairs between $K$ and $K'$, which carry
exactly the conditions ``no vertex of $K'$ is adjacent to all of $K$'' and ``no vertex of $K$ is
adjacent to all of $K'$''. All these sets are pairwise disjoint. Let $q_{s,t}$ be the probability
that an $s\times t$ matrix with independent Bernoulli($p$) entries has no row and no column full of
$1$s. Then
\[
\frac{\mathbb P(K,K'\text{ maximal})}{\mathbb P(K\text{ maximal})\,\mathbb P(K'\text{ maximal})}
=\frac{q_{k',k}}{(1-p^k)^{k'}(1-p^{k'})^{k}}\le\exp\bigl(2(k'p^k+kp^{k'})\bigr)
=1+O\Big(\frac{k_0\,\beta}{n}\Big),
\]
uniformly, since $p^k,p^{k'}\le e^{\tau'}\beta/n$ and $k,k'\le k_0$ on $\Wcl$. Summing over
these pairs gives at most $\mathbb E(M_W)^2$ times this factor.

Altogether, $\mathbb E(M_W^2)\le\mathbb E(M_W)^2\bigl(1+O((\ln n)^{c_4}/n)\bigr)$, after enlarging
$c_4$. Let $M'=M_n-M_W\ge0$; by Corollary~\ref{cor:clloc}, $\mathbb E(M')=o(\mathbb E(M_n))$. Hence
$\mathbb E|M_n-\mathbb E(M_n)|\le\sqrt{\mathrm{Var}(M_W)}+2\mathbb E(M')=o(\mathbb E(M_n))$. By Markov's
inequality, $M'/\mathbb E(M_n)\to0$ in probability, so $M_W/M_n\to1$ in probability; the same argument
with Corollary~\ref{cor:cltwopoint}(iii) gives the last claim, and Theorem~\ref{thm:clsecond} gives
the estimate of $\ln M_n$.
\end{proof}

Theorem~\ref{thm:clconc} is not the first concentration result for maximal cliques: by a
size-by-size second-moment argument, Olej\'ar and Toman~\cite[Lemma~3.2 and
Theorem~3.1]{OlejarToman97} show that, with high probability, the number of maximal cliques of each
relevant order is asymptotic to its expectation, from which $M_n/\mathbb E(M_n)\to1$ in probability
can be derived. The new points are the convergence in $L^1$ and the explicit variance bound for the
typical-size subcount $M_W$. As for the bipartite problem~\cite{BBDconcepts}, we do not claim that
$\mathrm{Var}(M_n)=o(\mathbb E(M_n)^2)$ for the full count.

\section{Hypergraphs}\label{sec:hyp}

In this section, $r\ge3$ is fixed.

\subsection{Notation and elementary facts}

We use the following facts on the polynomials $x\mapsto\binom xj$, $j\ge1$.
\begin{itemize}
\item[(B1)] Pascal's rule: $\binom{x+1}j-\binom xj=\binom x{j-1}$ for all real $x$.
\item[(B2)] $\binom xj=\binom x{j-1}\frac{x-j+1}{j}$ for all real $x$.
\item[(B3)] The polynomial $\binom xj$ has the simple roots $0,1,\dots,j-1$ and a positive leading
coefficient. By Rolle's theorem, its derivative has all its roots in $]0,j-1[$, and so does its
second derivative when $j\ge2$. Hence $\binom xj$ is increasing on $[j-1,+\infty[$, and convex there
when $j\ge2$.
\item[(B4)] As $x\to\infty$, uniformly for $|y|\le1$,
$\frac{d}{dx}\binom xj\big|_{x+y}=\frac{x^{j-1}}{(j-1)!}(1+O(1/x))$ and, for $j\ge2$,
$\frac{d^2}{dx^2}\binom xj\big|_{x+y}=\frac{x^{j-2}}{(j-2)!}(1+O(1/x))$.
\end{itemize}
For $n$ large enough, $N/L\ge1$, and by (B3) there is a unique real $K_n\ge r-1$ such that
\[
L\binom{K_n}{r-1}=N .
\]
We write $K=K_n$ when no confusion is possible, and set
\[
a_n=\lfloor K_n\rfloor,\qquad\theta_n=K_n-a_n\in[0,1[,\qquad
D_n=\frac{L\,K_n^{r-2}}{(r-2)!},\qquad s_n=\Big(\frac{(r-1)!\,N}{L}\Big)^{\frac1{r-1}},
\]
and, for an integer $k\ge1$ and a real $x$,
\[
z_k=np^{\binom k{r-1}},\qquad g(x)=xN-L\binom xr,\qquad
H_n=\frac{r-1}{r}\,N\,(K_n+1)-h(K_n)-\tfrac12\ln(2\pi K_n).
\]
The quantity $z_k$ is the expected number of vertices that extend a given clique of size $k$, so
that $\kr_k=\binom nkp^{\binom kr}(1-z_k/n)^{n-k}$.

\begin{lemma}\label{lem:hypbasic}
As $n\to\infty$:
\begin{itemize}
\item[(i)] $K_n=s_n+\frac{r-2}{2}+O(1/s_n)$; in particular $K_n\asymp N^{1/(r-1)}$, and
$D_n=(r-1)\frac{N}{K_n}\big(1+O(1/K_n)\big)\asymp N^{(r-2)/(r-1)}$.
\item[(ii)] $g(K_n)=\frac{r-1}{r}N(K_n+1)$, and, uniformly for real $\delta\in[-1,1]$,
\[
g(K_n+\delta)=g(K_n)+\frac{D_n}{2}\,\delta(1-\delta)+O\big(K_n^{r-3}\big).
\]
\item[(iii)] The sequence $(z_k)_{k\ge r-2}$ is decreasing, $z_{k+1}=z_k\,p^{\binom k{r-2}}$, and
$z_{a_n+1}<1\le z_{a_n}$. Moreover, $t_n:=\ln z_{a_n}=N-L\binom{a_n}{r-1}$ satisfies
$t_n=\theta_nD_n\big(1+O(1/K_n)\big)$, and $z_{a_n}\le e^{2D_n}$.
\end{itemize}
\end{lemma}

\begin{proof}
(i) Let $y=x-\frac{r-2}2$. Then $(r-1)!\binom x{r-1}=\prod_{i=0}^{r-2}(y+c_i)$ with
$c_i=\frac{r-2}2-i$, and $\sum_ic_i=0$, so that $(r-1)!\binom x{r-1}=y^{r-1}(1+O(y^{-2}))$. The
equation $(r-1)!\binom K{r-1}=s_n^{r-1}$ thus gives $K-\frac{r-2}{2}=s_n(1+O(s_n^{-2}))$. Next,
by (B2), $N/K=L\binom K{r-1}/K=\frac{LK^{r-2}}{(r-1)!}(1+O(1/K))$, which gives the claim on
$D_n$.

(ii) By (B2) and the definition of $K$,
$L\binom Kr=L\binom K{r-1}\frac{K-r+1}{r}=N\frac{K-r+1}{r}$, hence
$g(K)=NK-N\frac{K-r+1}r=\frac{r-1}rN(K+1)$. By (B1), $g(K+1)-g(K)=N-L\binom K{r-1}=0$. The
function $\varphi(\delta)=g(K+\delta)-g(K)$ thus vanishes at $\delta=0$ and $\delta=1$, and the
remainder of Lagrange interpolation at these two nodes gives, for every real $\delta$,
$\varphi(\delta)=\frac12\varphi''(\xi)\,\delta(\delta-1)$ for some $\xi$ between $\min(0,\delta)$ and
$\max(1,\delta)$. Since $\varphi''(\xi)=-L\frac{d^2}{dx^2}\binom xr\big|_{K+\xi}$ and $|\xi|\le1$
for $\delta\in[-1,1]$, (B4) gives
$\varphi(\delta)=\frac{D_n}2\delta(1-\delta)(1+O(1/K))$, and $|\delta(1-\delta)|\le2$.

(iii) The monotonicity follows from (B3), and $z_{k+1}=z_kp^{\binom k{r-2}}$ from (B1). Since
$a_n\le K<a_n+1$ and $\binom x{r-1}$ is increasing on $[r-2,+\infty[$, we have
$L\binom{a_n}{r-1}\le N<L\binom{a_n+1}{r-1}$, i.e.\ $z_{a_n+1}<1\le z_{a_n}$. By the mean value
theorem and (B4), $t_n=L\big(\binom K{r-1}-\binom{a_n}{r-1}\big)=L\theta_n\frac{K^{r-2}}{(r-2)!}(1+O(1/K))$.
Finally, $t_n\le L\binom{a_n+1}{r-1}-L\binom{a_n}{r-1}=L\binom{a_n}{r-2}\le D_n(1+O(1/K))\le2D_n$.
\end{proof}

\subsection{Only two sizes contribute}

\begin{theorem}\label{thm:hyptwo}
Let $r\ge3$ and $p\in\,]0,1[$ be fixed. As $n\to\infty$,
\[
\sum_{k\notin\{a_n,a_n+1\}}\kr_k=O\Big(\frac{1}{K_n}\Big)\,\kr_{a_n+1},
\]
and, uniformly for $k\in\{a_n,a_n+1\}$,
\[
\ln\kr_k=g(k)-h(k)-\tfrac12\ln(2\pi k)-z_k+o(1).
\]
Consequently,
\[
\mathbb E(\Mr)=\bigl(1+o(1)\bigr)\sum_{k\in\{a_n,\,a_n+1\}}
\exp\Big(kN-L\binom kr-h(k)-\tfrac12\ln(2\pi k)-n\,p^{\binom k{r-1}}\Big).
\]
\end{theorem}

\begin{proof}
\emph{The two central terms.} Let $k\in\{a_n,a_n+1\}$, so that $k=K+O(1)$ and $k^2=o(n)$. By
\eqref{eq:Stirling} and $0\ge\ln\big((n)_k/n^k\big)\ge-k^2/n$,
$\ln\binom nk=kN-h(k)-\frac12\ln(2\pi k)+O(1/k+k^2/n)$. By Lemma~\ref{lem:hypbasic}(iii),
$z_k\le z_{a_n}\le e^{2D_n}=n^{o(1)}$, since $D_n=o(N)$. Hence $q_k=z_k/n\le n^{-1/2}$ for $n$
large, and $\ln(1-q_k)=-q_k+O(q_k^2)$ gives
$(n-k)\ln(1-q_k)=-z_k+O(kz_k/n+z_k^2/n)=-z_k+o(1)$. Summing, we get the estimate of $\ln\kr_k$.

\emph{Large sizes.} Let $k\ge a_n+1$. Then $z_k\le z_{a_n+1}<1$ by Lemma~\ref{lem:hypbasic}(iii),
so $q_k\le1/n\le1/2$. By (B1),
\[
\frac{\kr_{k+1}}{\kr_k}=\frac{n-k}{k+1}\,p^{\binom k{r-1}}\,
\frac{(1-q_{k+1})^{n-k-1}}{(1-q_k)^{n-k}}\le\frac{z_k}{k+1}\,e^{2(n-k)q_k}\le\frac{e^2}{k+1},
\]
using $1-t\ge e^{-2t}$ on $[0,1/2]$. Hence, for $n$ large,
$\sum_{k\ge a_n+2}\kr_k\le\kr_{a_n+1}\sum_{j\ge1}\big(\frac{e^2}{a_n+2}\big)^j
\le\frac{2e^2}{a_n+2}\,\kr_{a_n+1}$.

\emph{Small sizes.} Recall that $\kr_k=0$ for $k\le r-2$. Let $r-1\le k\le a_n-1$. Since
$n-k\ge n/2$ and $1-q\le e^{-q}$, we have $\kr_k\le n^k\exp(-(n-k)q_k)\le\exp(kN-z_k/2)$. By
Lemma~\ref{lem:hypbasic}(iii), (B1) and (B3),
$\ln z_k\ge\ln z_{a_n-1}=L\big(\binom K{r-1}-\binom{a_n-1}{r-1}\big)\ge
L\big(\binom K{r-1}-\binom{K-1}{r-1}\big)
=L\binom{K-1}{r-2}\ge\frac{L(K-1)}2$ for $n$ large, since
$\binom xj\ge x/2$ for $x\ge2j$. Hence
\[
\sum_{k\le a_n-1}\kr_k\le\exp\Big(KN+\ln K-\tfrac12e^{L(K-1)/2}\Big).
\]
On the other hand, the estimate of $\ln\kr_{a_n+1}$ and Lemma~\ref{lem:hypbasic}(ii), with
$\delta=1-\theta_n\in\,]0,1]$ and $\delta(1-\delta)\ge0$, give
$\ln\kr_{a_n+1}\ge g(K)-O(K^{r-3})-O(K\ln K)-1\ge\frac{r-1}rNK-O(K\ln K+K^{r-3})\ge0$. Since
$KN=O(K^r)$ by Lemma~\ref{lem:hypbasic}(i) and $e^{L(K-1)/2}/K^{r+1}\to\infty$, the sum over
$k\le a_n-1$ is $o(\kr_{a_n+1}/K_n)$.

\emph{Conclusion.} The three parts give the first two claims; the last one follows, since
$\ln\binom nk-kN+h(k)+\frac12\ln(2\pi k)=o(1)$ and $(n-k)\ln(1-q_k)+z_k=o(1)$ for
$k\in\{a_n,a_n+1\}$.
\end{proof}

\subsection{Explicit expansion and oscillations}

\begin{theorem}\label{thm:hypexp}
Let $r\ge3$ and $p\in\,]0,1[$ be fixed. Uniformly in $n$,
\[
\ln\mathbb E(\Mr)=H_n+\frac{D_n}2\,\theta_n(1-\theta_n)+O\big(\ln K_n+K_n^{r-3}\big).
\]
\end{theorem}

\begin{proof}
For $|\delta|\le1$, $h(K+\delta)-h(K)=\int_K^{K+\delta}\ln t\,dt=\delta\ln K+O(1/K)$ and
$\frac12\ln(2\pi(K+\delta))=\frac12\ln(2\pi K)+O(1/K)$. By Theorem~\ref{thm:hyptwo} and
Lemma~\ref{lem:hypbasic}(ii), for $k=K+\delta$ with $\delta\in\{-\theta_n,1-\theta_n\}$,
\[
\ln\kr_k=H_n+\frac{D_n}2\delta(1-\delta)-\delta\ln K-z_k+O(K^{r-3})+o(1).
\]
For $\delta=1-\theta_n$, we get
$\ln\kr_{a_n+1}=H_n+\frac{D_n}2\theta_n(1-\theta_n)+O(\ln K+K^{r-3})$, since
$0<z_{a_n+1}<1$. For $\delta=-\theta_n$, the term
$\frac{D_n}2\delta(1-\delta)=-\frac{D_n}2\theta_n(1+\theta_n)$ is nonpositive and
$z_{a_n}\ge1$, so $\ln\kr_{a_n}\le H_n+\ln K+O(K^{r-3}+1)$. Since
$\ln\mathbb E(\Mr)=\ln\big(\kr_{a_n}+\kr_{a_n+1}\big)+o(1)$ lies between
$\ln\kr_{a_n+1}+o(1)$ and $\ln2+\max(\ln\kr_{a_n},\ln\kr_{a_n+1})+o(1)$, and
$\frac{D_n}2\theta_n(1-\theta_n)\ge0$, the claim follows.
\end{proof}

\begin{corollary}\label{cor:hyposc}
Let $r\ge3$ and $p\in\,]0,1[$ be fixed. Then
\[
\frac{\ln\mathbb E(\Mr)-H_n}{D_n}=\frac12\,\theta_n(1-\theta_n)+o(1),
\]
and the set of limit points of $\big(\ln\mathbb E(\Mr)-H_n\big)/D_n$ is the interval $[0,\frac18]$.
In particular, there is no constant $c$ such that
$\ln\mathbb E(\Mr)=H_n+cD_n+o(D_n)$: the rounding of $K_n$ produces oscillations of order
$D_n\asymp(\ln n)^{(r-2)/(r-1)}$.
\end{corollary}

\begin{proof}
The first claim follows from Theorem~\ref{thm:hypexp}, since $\ln K_n+K_n^{r-3}=o(K_n^{r-2})=o(D_n)$.
The function $\theta\mapsto\frac12\{\theta\}(1-\{\theta\})$ is continuous and $1$-periodic, with
image $[0,\frac18]$. The sequence $K_n$ tends to infinity, and, by the mean value theorem and (B4),
$K_{n+1}-K_n\le\frac{\ln(1+1/n)}{L\,\frac{d}{dx}\binom x{r-1}|_{x=K_n}}\to0$. Lemma~\ref{lem:frac}
gives the second claim.
\end{proof}

The expansion can be written in terms of $n$ only.

\begin{corollary}\label{cor:hypexplicit}
Let $r\ge3$, $p\in\,]0,1[$ be fixed, and $s_n=\big((r-1)!\ln n/L\big)^{1/(r-1)}$. Then
\[
\ln\mathbb E(\Mr)=\frac{r-1}{r}\,s_n\ln n+\frac{r-1}{2}\ln n-s_n\ln s_n
+O\Big((\ln n)^{\frac{r-2}{r-1}}\Big).
\]
In particular, $\ln\mathbb E(\Mr)\sim c_r(\ln n)^{r/(r-1)}$ with
$c_r=\frac{r-1}{r}\big(\frac{(r-1)!}{L}\big)^{1/(r-1)}$. For $r=3$,
\[
\ln\mathbb E(M^{(3)}_n)=\frac{2\sqrt2}{3\sqrt L}(\ln n)^{3/2}+\ln n
-\frac12\sqrt{\frac{2\ln n}{L}}\,\ln\frac{2\ln n}{L}+O\big(\sqrt{\ln n}\big).
\]
\end{corollary}

\begin{proof}
By Lemma~\ref{lem:hypbasic}(i), $K=s_n+\frac{r-2}2+O(1/s_n)$, so
$\frac{r-1}rN(K+1)=\frac{r-1}rNs_n+\frac{r-1}2N+O(N/s_n)$, and
$h(K)=s_n\ln s_n+O(s_n)$. Moreover, $N/s_n\asymp s_n^{r-2}\asymp N^{(r-2)/(r-1)}$,
$s_n=O(N/s_n)$ since $r\ge3$, and $D_n$, $\ln K_n$ and $K_n^{r-3}$ are $O(N/s_n)$. Theorem~\ref{thm:hypexp}
gives the claim. For $r=3$, $s_n=\sqrt{2N/L}$ and $s_n\ln s_n=\frac12\sqrt{2N/L}\ln(2N/L)$.
\end{proof}

For $r\ge4$, the term $s_n\ln s_n$ is of smaller order than the error term, which is of the order of
the oscillation of Corollary~\ref{cor:hyposc}; it is kept to show the analogy with $r=3$.

\subsection{Which of the two sizes dominates}

\begin{proposition}\label{prop:hyptrans}
Let $r\ge3$ and $p\in\,]0,1[$ be fixed, and $t_n=\ln z_{a_n}\ge0$ as in
Lemma~\ref{lem:hypbasic}(iii). Then
\[
\ln\frac{\kr_{a_n+1}}{\kr_{a_n}}=t_n+e^{t_n}-z_{a_n+1}-\ln a_n+o(1),\qquad0<z_{a_n+1}<1.
\]
Consequently:
\begin{itemize}
\item[(i)] if $\theta_nD_n-\ln\ln K_n\to+\infty$, then $\mathbb E(\Mr)\sim\kr_{a_n+1}$: almost all
maximal cliques have size $a_n+1=\lceil K_n\rceil$; this holds in particular when
$\theta_n\ge\varepsilon$ for a fixed $\varepsilon>0$;
\item[(ii)] if $\theta_nD_n\le(1-\varepsilon)\ln\ln K_n$ for a fixed $\varepsilon>0$, then
$\mathbb E(\Mr)\sim\kr_{a_n}$: almost all maximal cliques have size $a_n=\lfloor K_n\rfloor$;
\item[(iii)] in the intermediate regime, both sizes may contribute.
\end{itemize}
If moreover $\theta_n\in[\varepsilon,1-\varepsilon]$, then $z_{a_n+1}\to0$ and
$\ln\mathbb E(\Mr)=g(a_n+1)-h(a_n+1)-\frac12\ln(2\pi(a_n+1))+o(1)$.
\end{proposition}

\begin{proof}
By Theorem~\ref{thm:hyptwo} and (B1),
$\ln\kr_{a_n+1}-\ln\kr_{a_n}=\big(N-L\binom{a_n}{r-1}\big)-\big(h(a_n+1)-h(a_n)\big)
-\frac12\ln\frac{a_n+1}{a_n}-z_{a_n+1}+z_{a_n}+o(1)$, and
$h(a_n+1)-h(a_n)=\ln a_n+O(1/a_n)$; this is the formula, with $z_{a_n}=e^{t_n}$. By
Lemma~\ref{lem:hypbasic}(iii), $t_n=\theta_nD_n(1+O(1/K_n))$. In case~(i), distinguishing whether
$\theta_nD_n\le2\ln\ln K_n$ or not, we get $t_n-\ln\ln a_n\to+\infty$, so
$e^{t_n}/\ln a_n\to+\infty$ and the ratio tends to infinity; Theorem~\ref{thm:hyptwo} gives
$\mathbb E(\Mr)\sim\kr_{a_n+1}$. In case~(ii), $t_n\le(1-\frac\varepsilon2)\ln\ln a_n$ for $n$ large, so
$t_n+e^{t_n}-\ln a_n\le\ln\ln a_n+(\ln a_n)^{1-\varepsilon/2}-\ln a_n\to-\infty$. Finally, if
$\theta_n\le1-\varepsilon$, then
$-\ln z_{a_n+1}=L\big(\binom{a_n+1}{r-1}-\binom K{r-1}\big)\ge\frac\varepsilon2D_n\to\infty$
by the mean value theorem and (B4), so $z_{a_n+1}\to0$, and the last formula follows from~(i) and
Theorem~\ref{thm:hyptwo}.
\end{proof}

Thus the smaller size $\lfloor K_n\rfloor$ dominates only when $K_n$ lies within distance
$O(\ln\ln K_n/D_n)$ above an integer, and the transition between the two sizes takes place when
$t_n+e^{t_n}\approx\ln a_n$, i.e.\ $\theta_n\sim\ln\ln K_n/D_n$.

\begin{remark}\label{rem:r3}
For $r=3$, $\binom x3$ is a cubic polynomial and the computation of
Lemma~\ref{lem:hypbasic}(ii) is exact:
$g(K+\delta)-g(K)=\frac{L(K-1)}2\delta(1-\delta)
+\frac L6\delta(1-\delta)(1+\delta)$. With
$K_n=\frac12\big(1+\sqrt{1+8N/L}\big)$ and $\delta=1-\theta_n$, the last statement of
Proposition~\ref{prop:hyptrans} becomes, uniformly for $\theta_n\in[\varepsilon,1-\varepsilon]$,
\[
\ln\mathbb E(M^{(3)}_n)=H_n+\frac{LK_n}{2}\theta_n(1-\theta_n)
-\frac L6\theta_n(1-\theta_n^2)-(1-\theta_n)\ln K_n+o(1),
\]
where $H_n=\frac{L(K_n^3-K_n)}3-h(K_n)-\frac12\ln(2\pi K_n)$.
\end{remark}

\begin{remark}
Numerically, for $p=1/2$ and $n=10^k$ with $k\in\{6,12,24,48,96,192\}$, the logarithm of the
two-term formula of Theorem~\ref{thm:hyptwo} differs from $\ln\mathbb E(\Mr)$, computed from
Lemma~\ref{lem:exact}, by less than $0.08$ for $r=3$, and by less than $0.011$ for $r=4$ except for
$n=10^6$ ($0.29$). The two sizes $a_n$ and $a_n+1$ carry at least $91\%$ of $\mathbb E(M^{(3)}_n)$
and, for $n\ge10^{12}$, at least $99.4\%$ of $\mathbb E(M^{(4)}_n)$. The formula of
Remark~\ref{rem:r3} differs from $\ln\mathbb E(M^{(3)}_n)$ by $-0.41$ for $n=10^6$, where
$\theta_n\approx0.83$ and $z_{a_n+1}$ is not yet small, and by less than $0.08$ for the other values.
The convergence in Corollary~\ref{cor:hyposc} is slow, because its error term is
$O(\ln K_n/D_n)$ for $r=3$ and $O(1/K_n)$ for $r\ge4$.
\end{remark}

\subsection{Comparison with the conjecture of Sakurai and Tokushige}

Sakurai and Tokushige~\cite[Conjecture~1]{SakuraiT22} conjectured that, for every $r\ge2$,
\[
\mathbb E(\Mr)=\exp\bigg(\Big(\frac{\ln n}{L}\Big)^{\frac1{r-1}}
\Big(\Big(1-\frac1{r!}\Big)\ln n-\frac1{r-1}\ln\ln n+O(1)\Big)\bigg),
\]
and proved it for $r=2$.

\begin{corollary}\label{cor:conj}
For every $r\ge3$ and $p\in\,]0,1[$,
\[
\ln\mathbb E(\Mr)-\Big(\frac{\ln n}{L}\Big)^{\frac1{r-1}}\Big(1-\frac1{r!}\Big)\ln n
\sim\Big(c_r-\Big(1-\frac1{r!}\Big)L^{-\frac1{r-1}}\Big)(\ln n)^{\frac r{r-1}}\to+\infty,
\]
so that the conjecture of~\cite{SakuraiT22} does not hold for any $r\ge3$.
\end{corollary}

\begin{proof}
By Corollary~\ref{cor:hypexplicit}, it suffices to check that
$c_rL^{1/(r-1)}=\frac{r-1}r\big((r-1)!\big)^{1/(r-1)}>1-\frac1{r!}$. For $r=3$, this reads
$\frac{2\sqrt2}3\approx0.943>\frac56$. Since $(m!)^{1/m}$ is nondecreasing in $m$ (because
$(m+1)^m\ge m!$) and $\frac{r-1}r$ is increasing, for $r\ge4$ the left-hand side is at least
$\frac34\,6^{1/3}>1.36>1$. The conjectured error term is
$O\big((\ln n)^{1/(r-1)}\ln\ln n\big)=o\big((\ln n)^{r/(r-1)}\big)$.
\end{proof}

\begin{remark}
The conjectured leading coefficient $(1-\frac1{r!})L^{-1/(r-1)}$ is the value of
$k\ln n-Lk^r/r!$ at $k=(\ln n/L)^{1/(r-1)}$. This function of $k$ is maximal at $k=s_n$, which
is the location $K_n$ of the threshold up to $O(1)$, and its maximum is $\frac{r-1}rs_n\ln n$,
the leading term of Corollary~\ref{cor:hypexplicit}. For $r=2$ both points coincide, which is why
the conjecture holds in that case. Moreover, at $k=(\ln n/L)^{1/(r-1)}$ and $r\ge3$, the maximality
factor is $\exp\big(-n^{1-1/(r-1)!+o(1)}\big)$, so the corresponding term of
Lemma~\ref{lem:exact} is negligible. Numerically, for $r=3$, $p=1/2$ and $n=10^{192}$,
$\ln\mathbb E(M^{(3)}_n)\approx10872$, while the main term of the conjecture,
$(\frac{\ln n}L)^{1/2}\big(\frac56\ln n-\frac12\ln\ln n\big)$, is about $9227$.
\end{remark}

\subsection{Concentration}

Let $W^{(r)}_n=\{a_n+1\}\cup\{a_n\}$ if $z_{a_n}\le2\ln a_n$, and $W^{(r)}_n=\{a_n+1\}$ otherwise.
Let $M_W$ be the number of maximal cliques of $G^{(r)}(n,p)$ whose size belongs to $W^{(r)}_n$.

\begin{theorem}\label{thm:hypconc}
Let $r\ge3$ and $p\in\,]0,1[$ be fixed. Then $\mathbb E(M_W)=(1-o(1))\,\mathbb E(\Mr)$ and
\[
\frac{\mathrm{Var}(M_W)}{\mathbb E(M_W)^2}=O\Big(\frac{K_n^{11}}{n}\Big)
=O\Big(\frac{(\ln n)^{11/(r-1)}}{n}\Big).
\]
Consequently, $\Mr/\mathbb E(\Mr)\to1$ in $L^1$ and in probability; with probability $1-o(1)$, a
proportion $1-o(1)$ of the maximal cliques have size $\lfloor K_n\rfloor$ or $\lfloor K_n\rfloor+1$;
and $\ln\Mr=H_n+\frac{D_n}2\theta_n(1-\theta_n)+O(\ln K_n+K_n^{r-3})$ with probability $1-o(1)$.
\end{theorem}

\begin{proof}
\emph{First moment.} By Theorem~\ref{thm:hyptwo}, the sizes outside $\{a_n,a_n+1\}$ contribute
$o(\kr_{a_n+1})$. If $z_{a_n}>2\ln a_n$, then, by Proposition~\ref{prop:hyptrans} and $t_n\ge0$,
$\ln(\kr_{a_n+1}/\kr_{a_n})\ge z_{a_n}-1-\ln a_n+o(1)\ge\ln a_n-2\to\infty$, so the size $a_n$
also contributes $o(\kr_{a_n+1})$. Hence $\mathbb E(M_W)=(1-o(1))\mathbb E(\Mr)$.

\emph{Maximality factors.} A given set of $k$ vertices is a maximal clique with probability
$p^{\binom kr}\mu_k$, where $\mu_k=(1-q_k)^{n-k}$ and $q_k=z_k/n$. For $k\in W^{(r)}_n$, we have
$z_k\le\max(1,2\ln a_n)$, hence $q_k\le1/2$ and $\mu_k\ge e^{-2z_k}\ge\min(e^{-2},a_n^{-4})$.
Thus $1/(\mu_k\mu_{k'})\le e^4(a_n+1)^8$ for $k,k'\in W^{(r)}_n$.

We have $\mathbb E(M_W^2)=\sum\mathbb P(K\text{ and }K'\text{ are maximal cliques})$, over ordered
pairs of vertex sets with sizes $k,k'\in W^{(r)}_n$, including $K=K'$. Let $j=|K\cap K'|$.

\emph{Pairs with $j=0$.} The event ``$K$ is a maximal clique'' depends on the $r$-subsets of $K$
and on the $r$-sets with exactly $r-1$ vertices in $K$ and one vertex outside $K$; similarly for
$K'$. Since $K\cap K'=\emptyset$, an $r$-set cannot have $r-1$ vertices in $K$ and $r-1$ vertices
in $K'$, because $2(r-1)>r$ for $r\ge3$; and an $r$-set with $r-1\ge2$ vertices in $K$ is neither
an $r$-subset of $K'$ nor an $r$-set with $r-1$ vertices in $K'$. Hence the two events depend on
disjoint families of $r$-sets, and they are independent. These pairs contribute at most
$\mathbb E(M_W)^2$.

\emph{Pairs with $j\ge1$.} Dropping the maximality conditions, and since the common $r$-sets of the
two cliques are the $r$-subsets of $K\cap K'$,
\[
\mathbb P(K,K'\text{ maximal})\le p^{\binom kr+\binom{k'}r-\binom jr}
=p^{\binom kr}\mu_k\,p^{\binom{k'}r}\mu_{k'}\,\frac{p^{-\binom jr}}{\mu_k\mu_{k'}}.
\]
For fixed $K$, the number of sets $K'$ of size $k'$ with $|K\cap K'|=j$ is $\binom n{k'}h_j$,
with $h_j\le\binom kj\frac{(k')_j}{(n)_j}\le\big((a_n+1)^2/n\big)^j$ by a union bound. Hence
$h_jp^{-\binom jr}\le e^{G(j)}$ with
$G(j)=j\big(2\ln(a_n+1)-N\big)+L\binom jr$. For $1\le j\le r-1$,
$G(j)=j(2\ln(a_n+1)-N)\le G(1)$. On $[r-1,a_n+1]$, $G$ is convex by (B3), so its maximum is
attained at $j=r-1$ or $j=a_n+1$. By (B1), (B2) and the definition of $K$,
$L\binom{a_n+1}{r-1}\le L\binom{K+1}{r-1}=N+L\binom K{r-2}
=N\big(1+\frac{r-1}{K-r+2}\big)\le\frac32N$ for $n$ large, so
$L\binom{a_n+1}r\le\frac{3N}{2r}(a_n+1)\le\frac N2(a_n+1)$ and
$G(a_n+1)\le(a_n+1)\big(2\ln(a_n+1)-\frac N2\big)\le G(1)$ for $n$ large. Therefore
\[
\sum_{j=1}^{a_n+1}h_jp^{-\binom jr}\le(a_n+1)\,e^{G(1)}=\frac{(a_n+1)^3}{n},
\]
and the contribution of these pairs to $\mathbb E(M_W^2)$ is at most
$e^4(a_n+1)^{11}n^{-1}\,\mathbb E(M_W)^2$.

\emph{Conclusion.} We get
$\mathrm{Var}(M_W)\le e^4(a_n+1)^{11}n^{-1}\,\mathbb E(M_W)^2$, and
$K_n\asymp(\ln n)^{1/(r-1)}$. With $M'=\Mr-M_W\ge0$ and
$\mathbb E(M')=o(\mathbb E(\Mr))$,
$\mathbb E|\Mr-\mathbb E(\Mr)|\le\sqrt{\mathrm{Var}(M_W)}+2\mathbb E(M')=o(\mathbb E(\Mr))$. The other
claims follow from Markov's inequality applied to $M'$ and to the number of maximal cliques of size
outside $\{a_n,a_n+1\}$, and from Theorem~\ref{thm:hypexp}.
\end{proof}

\subsection{Graphs versus hypergraphs}

\begin{remark}\label{rem:compare}
In both cases, $\ln\kr_k$ is the sum of an entropy-energy term $g(k)-h(k)$ and of a maximality
term $-z_k$ (up to lower-order terms), where $\ln z_k=N-L\binom k{r-1}$. When $k$ increases by
one, $\ln z_k$ decreases by $L\binom k{r-2}$. For $r=2$ this step is the constant $L$: the
maximality term $-e^u$ varies smoothly over a window of $O(1)$ sizes, its balance with the entropy
term produces the shift $-\log\log\log n$ of the typical size and the term $\Scl$, and the
integrality of $k$ is felt through the periodic function $\delta_L$, at the scale
$\beta\asymp\ln\ln n$. For $r\ge3$ the step is of order $D_n\to\infty$: the maximality factor is
essentially $1$ for $k>K_n$ and super-exponentially small for $k<K_n$, so it acts as a sharp
threshold, and the cost of rounding $K_n$ up is given by the curvature of $g$, that is,
$\frac{D_n}2\theta_n(1-\theta_n)$, at the scale $D_n\asymp(\ln n)^{(r-2)/(r-1)}$. Formally, the
profile $\frac{D_n}2\theta(1-\theta)$ would be bounded for $r=2$, where $D_n=L$, and it is indeed absorbed
there by the $O(1)$ terms.
\end{remark}

\section{Conclusion and open questions}\label{sec:conclusion}

For graphs, the localisation of maximal cliques on two consecutive orders, the concentration of
the counts by order, and the quasi-polynomial order of their total number were established, with
high probability, by Olej\'ar and Toman~\cite{OlejarToman97}. We refine the first-moment analysis
by determining $\mathbb E(M_n)$ up to a factor $1+o(1)$ (Theorem~\ref{thm:clprecise}) and
identifying the oscillatory correction at the scale $\ln\ln n$, including its full interval of
limit points (Corollary~\ref{cor:closc}). We also locate the two contributing sizes around the
maximizer $k^\sharp$ of the profile $\Psi$, consistently with the localisation of Olej\'ar and Toman
(Corollary~\ref{cor:cltwopoint} and Remark~\ref{rem:OT}), and prove convergence in $L^1$ through an
explicit variance bound for the typical-size contribution (Theorem~\ref{thm:clconc}). For $r$-uniform hypergraphs
with $r\ge3$, only the sizes $\lfloor K_n\rfloor$ and $\lfloor K_n\rfloor+1$ contribute
(Theorem~\ref{thm:hyptwo}), the expectation oscillates at the scale
$(\ln n)^{(r-2)/(r-1)}$ (Corollary~\ref{cor:hyposc}), its leading term disproves Conjecture~1 of
Sakurai and Tokushige~\cite{SakuraiT22} (Corollary~\ref{cor:conj}), and $\Mr$ is concentrated
(Theorem~\ref{thm:hypconc}).

\paragraph{Open questions.}
Theorems~\ref{thm:clconc} and~\ref{thm:hypconc} rely on a second-moment argument restricted to the
typical sizes. Whether $\mathrm{Var}(\Mr)=o(\mathbb E(\Mr)^2)$ for the full count, and what the
order and the law of the fluctuations of $\Mr$ are, remain open.

The convergence in Corollary~\ref{cor:cltwopoint} is slow, of order $(\ln n)^{-c}$; a quantitative
version with an explicit threshold would be useful for moderate sizes. For $r\ge3$, the error term
of Theorem~\ref{thm:hypexp} could be refined into an expansion of $\ln\mathbb E(\Mr)$ up to $o(1)$
for all $\theta_n$, including the transition regime of Proposition~\ref{prop:hyptrans}.

Finally, it would be natural to let $p$ depend on $n$, and to compare the present results with
those of~\cite{BBDconcepts} for closed boxes of random $d$-dimensional binary tensors: there, almost
all closed boxes reduce to two-dimensional closed patterns, whereas the symmetric structures
studied here, maximal cliques of $r$-uniform hypergraphs, behave genuinely differently for
$r\ge3$.

\section*{Acknowledgements}
The author thanks Julien David and Alexandre Bazin for suggesting this topic
and for helpful informal discussions, and Taro Sakurai for bringing the work
of Olej\'ar and Toman to his attention and for his helpful comments on an
earlier version of this paper. This work was supported by the French National
Research Agency (ANR) under Grant ANR-23-CE48-0014 (project PAnDAG).


\begin{thebibliography}{9}

\bibitem{BBDconcepts}
O.~Bodini.
\newblock Formal concepts in random binary contexts: asymptotic enumeration, concentration, and
  higher-dimensional extensions.
\newblock In preparation.

\bibitem{BlasiusKS23}
T.~Bl\"asius, M.~Katzmann, and C.~Stegehuis.
\newblock Maximal cliques in scale-free random graphs.
\newblock arXiv:2309.02990, 2023.

\bibitem{BollobasE76}
B.~Bollob\'as and P.~Erd\H{o}s.
\newblock Cliques in random graphs.
\newblock \emph{Mathematical Proceedings of the Cambridge Philosophical Society}, 80(3):419--427,
  1976.

\bibitem{OlejarToman97}
D.~Olej\'ar and E.~Toman.
\newblock On the order and the number of cliques in a random graph.
\newblock \emph{Mathematica Slovaca}, 47(5):499--510, 1997.
\newblock \url{https://dml.cz/dmlcz/128939}.

\bibitem{OlverLBC10}
F.~W.~J. Olver, D.~W. Lozier, R.~F. Boisvert, and C.~W. Clark, editors.
\newblock \emph{NIST Handbook of Mathematical Functions}.
\newblock Cambridge University Press, 2010.

\bibitem{SakuraiT22}
T.~Sakurai and N.~Tokushige.
\newblock Counting cliques in a random graph.
\newblock arXiv:2208.07492, 2022.

\end{thebibliography}
\end{document}